\documentclass[11pt,reqno]{amsart}
\usepackage[letterpaper,textwidth=6.05in,textheight=8.65in,centering]{geometry}
\usepackage{amssymb}
\usepackage[hidelinks]{hyperref}
\hypersetup{pdftitle={A subquadratic bound for Borel coloring of digraphs of bounded outdegree}}
\newtheorem{theorem}{Theorem}[section]
\newtheorem{lemma}[theorem]{Lemma}
\newtheorem{question}[theorem]{Question}
\theoremstyle{definition}
\newcommand{\F}{\mathbb F}
\newcommand{\chiB}{\chi_{B}}
\newcommand{\outdeg}{\Delta^+}
\DeclareMathOperator{\lcs}{LCS}
\title{A subquadratic bound for Borel coloring of digraphs of bounded out-degree}
\date{}
\author{Ruijun Wang}
\begin{document}
\begin{abstract}
Let \(u(n)\) be the supremum of the finite Borel chromatic numbers of
Borel digraphs of outdegree at most \(n\). We prove that
\(u(n)\le Cn^{3/2}\) for a constant \(C\), with arbitrary
incoming degrees. We do not assume the graph is of bounded in-degree in this result.
\end{abstract}
\maketitle

\section{Introduction}

Let \(f_1,\ldots,f_n\) be Borel self-maps of a standard Borel space
\(X\). Let $D=(X,A)$ be the Borel digraph generated by these functions where

$$(x,y)\in A\Longleftrightarrow x\neq y \text{ and }f_i(x)=y\text{ for some }1\leq i\leq n.$$

Kechris, Solecki, and Todor\v{c}evi\'c asked whether the underlying graph admits a \(2n+1\)
Borel proper-coloring when the generators are bounded-to-one
\cite[Problem~4.9]{KST}. For arbitrary Borel generators, Kechris
and Marks \cite[Problem~5.8]{KM} ask whether
every such graph of finite Borel chromatic number admits
a \(2n+1\) Borel proper-coloring. The proposed bound is sharp already on a
finite space. On \(\mathbb Z/(2n+1)\mathbb Z\), the maps
\(x\mapsto x+i\), \(1\le i\le n\), generate a tournament with $2n+1$ vertices.

Chen proved the \(2n+1\) bound when the generators are bounded-to-one
\cite[Theorem~1.3]{Chen}. More precisely, if there is a finite \(k\)
such that every fiber of every \(f_i\) has at most \(k\) points, then
the graph admits a proper Borel \((2n+1)\)-coloring. For arbitrary Borel generators, Palamourdas proved the bound
\(\binom{n+2}{2}\) under the assumption of finite Borel chromatic
number \cite{Pal}. Meehan and Palamourdas improved this to
\(\binom{n+2}{2}-2\) for \(n\ge4\) \cite[Corollary~2.4]{MP}.

Orient each generating edge from \(x\) to \(f_i(x)\), keeping both
arcs when both occur. The resulting digraph has outdegree at most \(n\).
Conversely, every loopless Borel digraph of outdegree at most \(n\)
has such a presentation, as recalled in Section~\ref{sec:prelim}.
Write \(\chiB(D)\) for the Borel chromatic number of its underlying
graph and put
\[
 u(n)=\sup\bigl\{\chiB(D): D\text{ is a loopless Borel digraph},
       \ \outdeg(D)\le n,\ \chiB(D)<\aleph_0\bigr\}.
\]

\begin{theorem}\label{thm:main}
There is a constant \(C\) such that, for every integer
\(n\ge1\),
\[
                         u(n)\le C n^{3/2}.
\]
\end{theorem}

We don't know whether the bound is optimal.

\begin{question}
Is \(u(n)=2n+1\) for every \(n\ge1\)? Even the weaker asymptotic
question of whether \(u(n)=o(n^{3/2})\) remains open.
\end{question}

This paper is a collaboration with artificial intelligence. The AI model is gpt 6.2. The author has reviewed all AI-generated content.


\section{Preliminaries}\label{sec:prelim}

A Borel digraph \(D=(X,E)\) consists of a standard Borel space \(X\)
and a Borel subset \(E\subseteq X^2\) disjoint from the diagonal. Write
\(D^+(x)=\{y:(x,y)\in E\}\) and \(\outdeg(D)=\sup_x |D^+(x)|\).
A proper Borel \(k\)-coloring is a Borel map \(c:X\to[k]\), where
\([k]=\{1,\ldots,k\}\), such that \(c(x)\ne c(y)\) for every arc
\((x,y)\). When \(\outdeg(D)\le n\), the finite sections \(D^+(x)\)
can be enumerated by at most \(n\) partial Borel maps. Indeed, fix a
Borel linear order on \(X\) and take the first, second, and subsequent
elements of each section. These partial maps are Borel by the
Lusin--Novikov theorem \cite[Theorem~18.10]{Kec}. Extending each map
by \(x\mapsto x\) wherever it is undefined gives \(n\) total Borel
generators. In particular, testing a Borel condition on the outgoing
neighbors of \(x\) is a Borel operation.

For finite words \(U,V\), write \(\lcs(U,V)\) for the length of a
longest common subsequence. We also need the asymmetric quantity
\(\sigma(U,V)\). It is the largest \(r\) for which there are positions
\[
 a_1<\cdots<a_r \text{ in } U,\qquad
 b_1\le\cdots\le b_r \text{ in } V,\qquad
 U[a_j]=V[b_j]\quad(1\le j\le r).
\]
Afek et al.\ used common subsequences to control moves in the
finite musical chairs problem \cite[\S5.3]{ABFGLS}. Here the weak
inequality lets an outgoing neighbor stay at one position while the
vertex pointing to it advances.

\begin{lemma}\label{lem:color}
Let \(D\) have outdegree at most \(n\) and admit a proper Borel
\(k\)-coloring. Suppose \(W_1,\ldots,W_k\) are words of common
length \(N\) on a finite alphabet \(\mathcal A\) and
\[
                      n\,\sigma(W_i,W_j)<N\qquad(i\ne j).
\]
Then \(D\) admits a proper Borel coloring with palette \(\mathcal A\).
\end{lemma}

\begin{proof}
Fix a proper Borel \(k\)-coloring \(h\). At round zero each vertex
\(x\) displays the first letter of \(W_{h(x)}\). At each subsequent
round, simultaneously advance by one position every vertex displaying
the same letter as an outgoing neighbor. A vertex at the last position
stays there. All positions and displayed letters are Borel at each
round, by the enumeration above.

Suppose that \(x\) has a conflict at its last position. For each of
its first \(N-1\) positions, choose an outgoing neighbor witnessing
the conflict at the round when \(x\) left that position. Choose one
more witness for the conflict at the last position. For a fixed witness
\(y\), the positions witnessed in \(W_{h(x)}\) increase strictly,
and the corresponding positions in \(W_{h(y)}\) increase weakly.
As \(h(x)\ne h(y)\), this neighbor can witness fewer than \(N/n\)
positions. The at most \(n\) outgoing neighbors cannot account for
all \(N\) positions, a contradiction.

Every position is a nondecreasing, bounded integer function of time,
so each vertex eventually displays a constant letter. The resulting
map is Borel as a pointwise limit. If the endpoints of an arc had the
same eventual letter, then after both positions stabilized its source
would have a conflict. A conflict at the last position has just been
excluded, and a conflict at any earlier position forces an advance.
Thus the eventual coloring is proper.
\end{proof}

\section{Proof of the main theorem}

\subsection*{Ordered planes}
We use the plane orders in the proof of Bukh and Zhou's
Theorem~6 \cite[\S7]{BZ}. For an odd prime \(p\), let
\(\mathcal A=\F_p^3\), and represent field elements by the integers
\(0,\ldots,p-1\) when specifying an order. For \(t,a\in\F_p\), set
\[
 P_{t,a}=\{(x,y,z)\in\F_p^3:t^2x+ty+z=a\},
 \qquad K_t(x,y,z)=2tx+y .
\]
List the points of \(P_{t,a}\) in increasing order of \(K_t\), breaking
ties by increasing \(x\). Denote this word by \(V_{t,a}\).
There are \(B=p^2\) such words, each containing \(B\) distinct letters.

\begin{lemma}\label{lem:planes}
For distinct \((t,a),(s,b)\), we have
\(\lcs(V_{t,a},V_{s,b})\le2\).
\end{lemma}

\begin{proof}
If \(t=s\), the two planes are disjoint. If \(t\ne s\), put
\(d=(a-b)/(t-s)\). On their intersection,
\((t+s)x+y=d\), and \(x\) ranges over \(\F_p\), with \(y,z\)
uniquely determined. Thus the two ordering keys on the common points
are
\[
               K_t=d+(t-s)x,\qquad K_s=d-(t-s)x.
\]
Both are bijective on the intersection. Reading its points in order of
\(K_t\), the integer representatives of \(K_s=2d-K_t\) decrease
except for at most one wrap from \(0\) to \(p-1\). An increasing
subsequence contains at most one point from each of the two decreasing
runs. This proves the lemma.
\end{proof}

\subsection*{Encoding the initial colors}
Number the plane words \(V_1,\ldots,V_B\). To encode \(k\) initial
colors we use the periodic words with different run lengths of
Bukh and Ma \cite[\S1]{BM}. Set \(H=4B\), \(r_i=H^{i-1}\) for
\(1\le i\le k\), and \(M=B r_k\). Let \(T_i\) be the word on
\([B]\) obtained by repeating
\[
                       1^{r_i}\,2^{r_i}\cdots B^{r_i}
\]
to length \(M\). Here an exponent denotes repetition of a letter.
Since \(B r_i\) divides \(M\), each \(T_i\) consists of whole periods.

\begin{lemma}\label{lem:runs}
If \(i\ne j\), then \(\lcs(T_i,T_j)\le M/B+2M/H\).
\end{lemma}

\begin{proof}
By symmetry assume \(i<j\). In any interval of length \(L\) in \(T_i\),
a given symbol occurs at most \(L/B+2r_i\) times. The whole periods
inside the interval contribute at most \(L/B\), and the two partial
periods at its ends contribute at most \(r_i\) each.

Fix a common subsequence. For each constant run in \(T_j\) that it
uses, take the smallest interval of \(T_i\) containing the positions
matched to that run. These intervals are disjoint and their total
length is at most \(M\). There are at most \(M/r_j\) of them.
Summing the interval bound gives \(M/B+2M r_i/r_j\), and
\(r_i/r_j\le1/H\).
\end{proof}

For each \(i\), replace every symbol \(a\) of \(T_i\) by the plane
word \(V_a\). The resulting word \(W_i\) on \(\F_p^3\) consists of
\(M\) blocks of length \(B\).

\begin{lemma}\label{lem:expanded}
If \(i\ne j\), then \(\sigma(W_i,W_j)<7M\).
\end{lemma}

\begin{proof}
Fix a match with strictly increasing positions in \(W_i\) and weakly
increasing positions in \(W_j\). Wherever the same target position
occurs more than once, retain only its first occurrence. A deleted
match must be the first match in a new source block. Indeed, its
target position equals the preceding one, whereas a source block
contains no repeated letter. Thus we have deleted at most \(M-1\)
matches, and the remaining positions increase strictly in both words.

For each remaining match record the pair of block indices in which
it occurs. Both indices are nondecreasing. Whenever the pair changes,
their sum increases, so at most \(2M-1\) distinct pairs occur.
In a pair whose block labels differ, Lemma~\ref{lem:planes} allows
at most two matches. All such pairs together contribute fewer than
\(4M\) matches.

It remains to count the matches between blocks of the same label.
Number just these matches in their order of occurrence. Each source
block and each target block contains at most \(B\) of them, and its
matches occur consecutively in this numbering. Hence matches with
numbers in any fixed residue class modulo \(B\) have strictly
increasing block indices on both sides. Their common labels form a
common subsequence of \(T_i\) and \(T_j\). Summing over the \(B\)
residue classes bounds their total by \(B\,\lcs(T_i,T_j)\).

Adding back the deleted matches and applying Lemma~\ref{lem:runs}
gives
\[
 \sigma(W_i,W_j)
 < M+4M+B\left(\frac{M}{B}+\frac{2M}{H}\right)
 =\frac{13}{2}M<7M .\qedhere
\]
\end{proof}

\begin{proof}[Proof of Theorem~\ref{thm:main}]
Let \(D\) have outdegree at most \(n\) and fix a finite proper Borel
coloring with \(k\) colors. Choose an odd prime \(p\) with \(p^2\ge7n\).
The \(k\) words just constructed have length \(N=p^2 M\), and for
\(i\ne j\) they satisfy
\[
              n\,\sigma(W_i,W_j)<7nM\le p^2M=N.
\]
Lemma~\ref{lem:color} therefore gives a proper Borel coloring with the
\(p^3\) points of \(\F_p^3\). By Bertrand's postulate there is a prime
strictly between \(m=\lfloor\sqrt{7n}\rfloor\) and \(2m\). Since
\(m\ge2\), this prime is odd, satisfies \(p^2\ge7n\), and gives
\(p^3\le 8(7n)^{3/2}\). The bound is independent of \(k\) and of
the incoming degrees.
\end{proof}



\noindent\begin{minipage}{\textwidth}
\small
\textsc{School of Mathematical Sciences and School of Pre-university,}\\
\textsc{Dalian Minzu University}\\[0.4em]
\textit{Email address:}\enspace
\href{mailto:wangruijun@dlnu.edu.cn}{\texttt{wangruijun@dlnu.edu.cn}}
\end{minipage}

\begin{thebibliography}{99}

\bibitem{ABFGLS}
Y. Afek, Y. Babichenko, U. Feige, E. Gafni, N. Linial, and B. Sudakov,
\emph{Musical chairs}, SIAM J. Discrete Math. \textbf{28} (2014),
1578--1600. \href{https://doi.org/10.1137/12088478X}{doi:10.1137/12088478X}.

\bibitem{BM}
B. Bukh and J. Ma, \emph{Longest common subsequences in sets of words},
SIAM J. Discrete Math. \textbf{28} (2014), 2042--2049.
\href{https://doi.org/10.1137/140975000}{doi:10.1137/140975000}.

\bibitem{BZ}
B. Bukh and L. Zhou, \emph{Twins in words and long common subsequences
in permutations}, Israel J. Math. \textbf{213} (2016), 183--209.
\href{https://arxiv.org/abs/1307.0088}{arXiv:1307.0088}.

\bibitem{Chen}
J. Chen, \emph{Borel \((2n+1)\)-coloring for bounded degree function
graphs}, preprint (2026).
\href{https://arxiv.org/abs/2611.19846}{arXiv:2611.19846}.

\bibitem{Kec}
A. S. Kechris, \emph{Classical Descriptive Set Theory}, Graduate Texts
in Mathematics, vol.~156, Springer-Verlag, New York, 1995.

\bibitem{KM}
A. S. Kechris and A. S. Marks, \emph{Descriptive graph combinatorics},
\href{https://math.berkeley.edu/~marks/papers/combinatorics20book.pdf}{preliminary version},
October 9, 2020.

\bibitem{KST}
A. S. Kechris, S. Solecki, and S. Todor\v{c}evi\'c,
\emph{Borel chromatic numbers}, Adv. Math. \textbf{141} (1999), 1--44.
\href{https://doi.org/10.1006/aima.1998.1771}{doi:10.1006/aima.1998.1771}.

\bibitem{MP}
C. Meehan and K. Palamourdas, \emph{Borel chromatic numbers of graphs of
commuting functions}, Fund. Math. \textbf{253} (2021), 219--237.
\href{https://doi.org/10.4064/fm577-5-2020}{doi:10.4064/fm577-5-2020}.

\bibitem{Pal}
K. Palamourdas, \emph{\(1,2,3,\ldots,2n+1,\infty\)!},
Ph.D. thesis, University of California, Los Angeles, 2012.
\href{https://escholarship.org/uc/item/1075v66x}{UCLA eScholarship}.

\end{thebibliography}
\end{document}